\documentclass[a4paper,11pt]{amsart}

\usepackage{amsmath,amssymb,amsthm,latexsym,amscd,mathrsfs}
\usepackage{indentfirst}
\usepackage{stmaryrd}
\usepackage{graphicx}
\usepackage{extarrows}
\usepackage{multirow}
\usepackage{amsfonts}
\usepackage{color}
\usepackage{pictexwd,dcpic}
\usepackage{psfrag}
\usepackage{hyperref}
\usepackage{comment}
\usepackage{enumerate}

\numberwithin{equation}{section} \theoremstyle{plain}
\newtheorem{thm}{Theorem}[section]

\newtheorem{prop}[thm]{Proposition}
\newtheorem{lem}[thm]{Lemma}
\newtheorem{cor}[thm]{Corollary}

\newtheorem*{AI}{AI Assistance Disclosure}


\title[Entire austere graphs]{A Bernstein theorem for entire austere graphs}
\author[J. Ge]{Jianquan Ge}
\address{School of Mathematical Sciences, Beijing Normal University, Beijing 100875, P. R. China}
\email{jqge@bnu.edu.cn}
\author[K. Jia]{Kai Jia$^{*}$}
\address{School of Mathematical Sciences, Beijing Normal University, Beijing 100875, P. R. China}
\email{kk@mail.bnu.edu.cn}
\author[Y. Zhou]{Yi Zhou}
\address{School of Mathematical Sciences, Beijing Normal University, Beijing 100875, P. R. China}
\email{yizhou@bnu.edu.cn}
\thanks {$^{*}$ the corresponding author.}
\thanks{J. Ge is partially supported by the NSFC (No. 12571049) and the Fundamental Research Funds for the Central Universities.}
\thanks{Y. Zhou is partially supported by the NSFC (No. 12271040) and the Fundamental Research Funds for the Central Universities.}
\date{}
\begin{document}
\begin{abstract}
We prove that every entire austere graph in $\mathbb{R}^{n+1}$ is an affine hyperplane for all $n\geq1$.
For surfaces, austerity is equivalent to minimality, and therefore our result provides an extension of the classical Bernstein theorem to arbitrary dimensions. As a consequence, the austere points of a nonflat real-analytic entire graph form a set of measure zero.
\end{abstract}
\maketitle
	
\section{Introduction}\label{sec:introduction}
The classical Bernstein theorem states that every entire minimal graph in $\mathbb{R}^3$ is a plane \cite{Bernstein}.
For $n$-dimensional entire minimal graphs in $\mathbb{R}^{n+1}$, Bernstein's theorem was extended to $3\leq n\leq 7$ through the works of Fleming \cite{Fleming}, De Giorgi \cite{DeGiorgi}, Almgren \cite{Almgren} and Simons \cite{Simons}.
However, Bombieri--De Giorgi--Giusti \cite{BDG} constructed nonflat entire minimal graphs for $n\geq8$,
showing that minimality alone does not imply flatness in all dimensions.

A submanifold is said to be austere if, with respect to every normal direction,
all elementary symmetric polynomials of odd degree in the principal curvatures vanish,
or equivalently, the nonzero principal curvatures occur in oppositely signed pairs.
Thus every austere submanifold is minimal, while the converse holds  for curves and surfaces.
The concept of austere submanifolds was introduced by Harvey--Lawson \cite{HL} in an approach to constructing special Lagrangian submanifolds. Subsequently, Bryant \cite{Bryant} initiated the low-dimensional classification of austere submanifolds. Despite being a special class of minimal submanifolds, austere submanifolds exhibit rich geometric structures.
In recent years, Dajczer--Vlachos \cite{DV} and Ge--Zhou \cite{GZ} constructed new examples of austere submanifolds in real space forms.

The Simons cone in $\mathbb{R}^8$ is an area-minimizing cone with an isolated singularity,
which played a crucial role in the construction of nonflat entire minimal graphs \cite{BDG}.
In fact, the regular part of the Simons cone is an austere hypersurface,
which naturally raises the question of whether nonflat entire austere graphs exist.
Motivated by this, we establish the following Bernstein-type theorem.

\begin{thm}\label{thm:main}
Let $n\geq1$ and $f\in C^2(\mathbb{R}^n)$. If the graph
\begin{equation*}
M=\{(x,f(x)):x\in\mathbb{R}^n\}\subset\mathbb{R}^{n+1}
\end{equation*}
is austere, then $f$ is affine.
\end{thm}

Inspired by the real-analyticity of minimal graphs, we obtain the following consequence from Theorem \ref{thm:main}.
\begin{cor}\label{cor:analytic}
Let $f:\mathbb{R}^n\rightarrow\mathbb{R}$ be real-analytic and nonaffine.
Then the austere points on its graph form a set of measure zero.
\end{cor}

The austere condition in Theorem \ref{thm:main} requires, in addition to minimality, the vanishing of all higher odd-order mean curvatures. For comparison, Bernstein-type theorems of higher dimensions and codimensions typically impose conditions on the derivatives \cite{BG, Farina, Moser} and the Gauss map \cite{Ding, HJW, JXY18}.
Moreover, Theorem \ref{thm:main} cannot be extended to higher codimension without additional assumptions,
since the classical example $\{(z,z^2): z\in\mathbb{C}\}\subset\mathbb{C}^2$ is also a nonflat entire austere graph of codimension $2$.
Recently, Tsai--Tsui--Wan--Wang \cite{TTWW} constructed nonflat entire austere graphs of higher codimension by evolving planes.

The stability of minimal graphs led to the study of the stable Bernstein problem in $\mathbb{R}^{n+1}$, which was resolved affirmatively by do Carmo--Peng \cite{dCP}, Fischer-Colbrie--Schoen \cite{FCS} and Pogorelov \cite{Pogorelov} for $n=2$,
Chodosh--Li \cite{CL23, CL24} and Catino-Mastrolia-Roncoroni \cite{CMR} for $n=3$, Chodosh--Li--Minter--Stryker \cite{CLMS} for $n=4$,
Mazet \cite{Mazet} for $n=5$, and negatively by Bombieri--De Giorgi--Giusti \cite{BDG} for $n\geq7$.
More recently, Hong--Li--Wang \cite{HLW} announced a proof for the remaining case $n=6$.
Inspired by Reilly's study of $r$-minimal hypersurfaces which are critical points of the total $r$-th mean curvature functional \cite{Reilly}, we show that austere graphs are stable critical points of all the signed total $2q$-th mean curvature functionals
\begin{equation*}
\mathcal{F}_{2q}:=(-1)^q\int_M\sigma_{2q}\,dV_M,\quad 0\leq2q\leq n,
\end{equation*}
under compactly supported variations.
In fact, there exists a common positive solution $v$ of all the corresponding Jacobi equations \eqref{eq:jacobi}.
	
On a closed manifold, integrating an equation like \eqref{eq:jacobi} gives a positive integral equal to zero if the zeroth-order term is strictly positive. This observation motivates our proof. We introduce the Gauss parametrization to handle the possible degeneracy of the shape operator. The stability inequalities and the Euclidean volume growth give the integral estimates in Proposition \ref{prop:growth}. If the graph is nonflat, these estimates show that the leaf space of the relative nullity distribution on the maximum-rank subset has finite volume with respect to the metric induced by the Gauss map.
Since the leaf space $L$ may not be complete, we first multiply \eqref{eq:jacobi} by the test function and integrate over the entire graph, then integrate along the leaves to obtain the key identity \eqref{eq:average} on $L$.
Finite volume and the estimate in Lemma \ref{lem:energy} imply that its right side tends to zero, while the positivity of $v$ gives a strictly positive limit on the left, yielding a contradiction.
	
The paper is organized as follows. In Section \ref{sec:preliminaries}, we establish the Jacobi equations, stability inequalities and integral estimates for entire austere graphs. In Section \ref{sec:gauss}, we use the Gauss parametrization to derive estimates on the leaf space. In Section \ref{sec:fiber}, we prove the key integral identity and complete the proofs of Theorem \ref{thm:main} and Corollary \ref{cor:analytic}.

\section{Preliminaries}\label{sec:preliminaries}
Suppose that $n\ge1$ and $f\in C^2(\mathbb{R}^n)$.
Let $M=\{(x,f(x)):x\in\mathbb{R}^n\}\subset\mathbb{R}^{n+1}$ be the graph of $f$,
and let $F: M\rightarrow\mathbb{R}^{n+1}$ be the inclusion map.
Then $M$ is a complete properly embedded hypersurface with the upward unit normal
\begin{equation*}\label{eq:graphdata}
\nu:=\frac{(-Df,1)}{\sqrt{1+|Df|^2}}.
\end{equation*}
For the direction $e_{n+1}:=(0,\ldots,0,1)\in\mathbb{R}^{n+1}$, we define the angle function by
\begin{equation*}\label{eq:angle}
v:=\langle\nu,e_{n+1}\rangle=\frac1{\sqrt{1+|Df|^2}},
\end{equation*}
so that $0<v\leq1$.
Assume further that $M$ is an austere hypersurface.
Then $f$ satisfies the minimal graph equation
\begin{equation*}
\operatorname{div}\left(\frac{Df}{\sqrt{1+|Df|^2}}\right)=0,
\end{equation*}
and standard elliptic regularity implies that $f$ is smooth \cite[Lemma 17.16]{GT}.
Moreover, every entire minimal graph is area-minimizing, and we have the standard volume growth estimate \cite[(1.22)]{CM}
\begin{equation}\label{eq:area}
\operatorname{Vol}(M\cap B_R)\le C_nR^n,
\end{equation}
where $B_R$ denotes the ball of radius $R$ centered at the origin in $\mathbb{R}^{n+1}$,
and $C_n$ is a positive constant depending only on $n$.

\subsection{Newton transformations}\label{sec:newton}
Let $A$ be a self-adjoint operator on an $n$-dimensional inner product space with eigenvalues $\lambda_1,\ldots,\lambda_n$.
For each $1\leq r\leq n$, define the $r$-th elementary symmetric polynomial of $A$ by
\begin{equation}\label{eq:sigma-definition}
\sigma_r(A)=\sigma_r(\lambda_1,\ldots,\lambda_n)
=\sum_{1\le i_1<\cdots<i_r\le n}\lambda_{i_1}\cdots\lambda_{i_r}.
\end{equation}
Set $\sigma_0(A)=1$ and  $\sigma_r(A)=0$ for $r>n$. For $1\leq r\leq n$,
the Newton transformations  associated with $A$ are the self-adjoint operators defined recursively by
\begin{equation*}
T_0=\operatorname{Id},\quad
T_r=\sigma_r(A)\operatorname{Id}-AT_{r-1}.
\end{equation*}
Choose an orthonormal basis $\{E_1,\ldots,E_n\}$ such that $AE_i=\lambda_i E_i$ for each $1\leq i\leq n$.
Note that
\begin{equation*}
\sigma_r(\lambda_1,\ldots,\lambda_n)=\sigma_r(\lambda_1,\ldots,\widehat\lambda_i,\ldots,\lambda_n)
+\lambda_i\sigma_{r-1}(\lambda_1,\ldots,\widehat\lambda_i,\ldots,\lambda_n).
\end{equation*}
Then the recursive definition yields
\begin{equation}\label{eq:newtoneigen}
T_rE_i=\sigma_r(\lambda_1,\ldots,\widehat\lambda_i,\ldots,\lambda_n)E_i.
\end{equation}

From now on, we use $A$ to denote the shape operator of the austere graph $M$ with respect to the unit normal vector field $\nu$.
Then $\sigma_r=\sigma_r(A)$ is the unnormalized $r$-th mean curvature in the principal curvatures.
Recall that a hypersurface is austere if and only if $\sigma_{2q+1}=0$ for all $1\leq 2q+1\leq n$, or equivalently,
the nonzero principal curvatures occur in oppositely signed pairs.
Set
\begin{equation*}
\widetilde{\sigma}_{2q}:=(-1)^q\sigma_{2q},\quad
\widetilde{T}_{2q}:=(-1)^qT_{2q}.
\end{equation*}
The following lemma establishes the positivity properties of $\widetilde{\sigma}_{2q}$ and $\widetilde{T}_{2q}$.
\begin{lem}\label{lem:positive}
For each $0\leq q\leq\big\lfloor\frac{n}{2}\big\rfloor$, we have
\begin{equation*}
\widetilde\sigma_{2q}\geq0 \quad\mbox{and}\quad
0\le\widetilde T_{2q}\leq\widetilde\sigma_{2q}\operatorname{Id}.
\end{equation*}
\end{lem}
\begin{proof}
Fix an arbitrary point on $M$.
Let $\lambda_1,-\lambda_1,\ldots,\lambda_k,-\lambda_k$ be the nonzero principal curvatures at this point.
Then the identity
\begin{equation*}
\sum_{r=0}^n\sigma_rt^r=\det(\operatorname{Id}+tA)
=\prod_{i=1}^k(1-\lambda_i^2t^2)
\end{equation*}
implies that
\begin{equation}\label{eq:austere-symmetric}
\sigma_{2q+1}=0 \quad\mbox{and}\quad
\widetilde{\sigma}_{2q}=\sigma_q(\lambda_1^2,\ldots,\lambda_k^2)\geq0.
\end{equation}
For $q=0$, we have $\widetilde{T}_0=\operatorname{Id}$ and $\widetilde{\sigma}_0=1$.
For each $q\geq1$, it follows from \eqref{eq:newtoneigen} and \eqref{eq:austere-symmetric} that
\begin{equation}\label{eq:signedeigen}
\left.\widetilde{T}_{2q}\right|_{V_\lambda}=
\begin{cases}
\,\sigma_q(\lambda_1^2,\ldots,\widehat{\lambda_i^2},\ldots,\lambda_k^2)\operatorname{Id}\quad
&\mbox{if}\ \lambda=\pm\lambda_i,\\
\,\sigma_q(\lambda_1^2,\ldots,\lambda_k^2)\operatorname{Id} &\mbox{if}\ \lambda=0,
\end{cases}
\end{equation}
where $V_\lambda$ denotes the principal space of $A$ corresponding to the principal curvature $\lambda$.
Since $\lambda_i^2\geq0$, we have
\begin{equation*}
0\le\sigma_q(\lambda_1^2,\ldots,\widehat{\lambda_i^2},\ldots,\lambda_k^2)
\le\sigma_q(\lambda_1^2,\ldots,\lambda_k^2)=\widetilde\sigma_{2q}.
\end{equation*}
Hence, as self-adjoint operators, $0\le\widetilde{T}_{2q}\leq\widetilde{\sigma}_{2q}\operatorname{Id}$.
\end{proof}

\subsection{Stability and curvature estimates}
Motivated by Reilly's study of $r$-minimal hypersurfaces 
\cite[Theorems B and C, Proposition C]{Reilly}, we give the following three propositions for entire austere graphs:
Proposition \ref{prop:jacobi} means that the angle function $v$ is a common positive solution of the Jacobi equations for
the signed total $2q$-th mean curvature functionals $\mathcal{F}_{2q}$, $0\leq 2q\leq n$;
Proposition \ref{prop:stability} establishes the stability inequalities under compactly supported variations;
Proposition \ref{prop:growth} gives the growth estimate of the signed total $2q$-th mean curvature.
Here $\nabla$ and $\operatorname{div}$ denote the gradient and the divergence operator on $M$, respectively.

\begin{prop}\label{prop:jacobi}
For each $0\leq q\leq\big\lfloor\frac{n}{2}\big\rfloor$, the angle function $v$ satisfies
\begin{equation}\label{eq:jacobi}
\operatorname{div}(\widetilde T_{2q}\nabla v)+(2q+2)\widetilde\sigma_{2q+2}v=0.
\end{equation}
\end{prop}
\begin{proof}
Since $\sigma_1=\sigma_{2q+1}=0$, applying \cite[Proposition C]{Reilly} with $r=2q$ and $\phi=v$,
and then multiplying both sides by $(-1)^q$, we obtain \eqref{eq:jacobi}.
\end{proof}

\begin{prop}\label{prop:stability}
For each $0\leq q\leq\big\lfloor\frac{n}{2}\big\rfloor$ and any $\varphi\in C_c^\infty(M)$,
\begin{equation}\label{eq:ground}
\int_M\left(\langle\widetilde T_{2q}\nabla\varphi,\nabla\varphi\rangle
-(2q+2)\widetilde\sigma_{2q+2}\varphi^2\right)dV_M\geq0.
\end{equation}
In particular,
\begin{equation}\label{eq:stability}
(2q+2)\int_M\widetilde\sigma_{2q+2}\varphi^2\,dV_M
\leq\int_M\langle\widetilde T_{2q}\nabla\varphi,\nabla\varphi\rangle\,dV_M
\leq\int_M\widetilde\sigma_{2q}|\nabla\varphi|^2\,dV_M.
\end{equation}
\end{prop}
\begin{proof}
Multiplying \eqref{eq:jacobi} by $\varphi^2/v$ and integrating by parts, we obtain
\begin{align}
(2q+2)\int_M\widetilde\sigma_{2q+2}\varphi^2\,dV_M
&=\int_M\langle\widetilde T_{2q}\nabla v,\nabla(\varphi^2/v)\rangle\,dV_M\notag\\
&=\int_M\left(\frac{2\varphi}{v}\langle\widetilde T_{2q}\nabla v,\nabla\varphi\rangle
-\frac{\varphi^2}{v^2}\langle\widetilde T_{2q}\nabla v,\nabla v\rangle\right)dV_M.\label{eq:jacobi_test}
\end{align}
A direct calculation shows that
\begin{equation*}
v^2\langle\widetilde T_{2q}\nabla(\varphi/v),\nabla(\varphi/v)\rangle
=\langle\widetilde T_{2q}\nabla\varphi,\nabla\varphi\rangle
-\frac{2\varphi}{v}\langle\widetilde T_{2q}\nabla v,\nabla\varphi\rangle+\frac{\varphi^2}{v^2}\langle\widetilde T_{2q}\nabla v,\nabla v\rangle.
\end{equation*}
Combining \eqref{eq:jacobi_test} with the above identity, we obtain
\begin{equation*}
\int_M\left(\langle\widetilde{T}_{2q}\nabla\varphi,\nabla\varphi\rangle
-(2q+2)\widetilde{\sigma}_{2q+2}\varphi^2\right)dV_M
=\int_Mv^2\langle\widetilde T_{2q}\nabla(\varphi/v),
\nabla(\varphi/v)\rangle\,dV_M\geq0.
\end{equation*}
The second inequality in \eqref{eq:stability} follows from Lemma \ref{lem:positive}.
\end{proof}

\begin{prop}\label{prop:growth}
For each $0\leq q\leq\big\lfloor\frac{n}{2}\big\rfloor$ and each $R>0$,
\begin{equation}\label{eq:growth}
\int_{M\cap B_R}\widetilde\sigma_{2q}\,dV_M\le C_{n,q}R^{n-2q},
\end{equation}
where $C_{n,q}$ is a positive constant depending only on $n$ and $q$.
\end{prop}
\begin{proof}
Fix a cutoff function $\psi\in C^\infty(\mathbb{R})$ satisfying $0\leq\psi\leq1$, $\psi=1$ on $(-\infty,1]$, and
$\psi=0$ on $[4,\infty)$. Define
\begin{equation}\label{eq:cutoff}
\varphi_R:=\psi(|F|^2/R^2).
\end{equation}
Then we have $\operatorname{supp}\varphi_R\subset M\cap\overline B_{2R}$, and hence $\varphi_R\in C_c^\infty(M)$.
A direct calculation shows that
\begin{equation}\label{eq:cutoffnabla}
\nabla\varphi_R=\frac2{R^2}\psi'(|F|^2/R^2)F^\top,
\end{equation}
where $F^\top:=F-\langle F,\nu\rangle\nu$ denotes the tangential component of $F$.
It follows from $\operatorname{supp}\psi'\subset[1,4]$ and $|F^\top|\leq|F|$ that
\begin{equation*}
|\nabla\varphi_R|\le\frac{4\|\psi'\|_\infty}{R},
\end{equation*}
where $\|\psi'\|_\infty:=\sup_{t\in\mathbb R}|\psi'(t)|$.
Since $\varphi_R=1$ on $M\cap B_R$ and $\widetilde\sigma_{2q+2}\geq0$, applying \eqref{eq:stability} with $\varphi=\varphi_R$ gives
\begin{equation}\label{eq:growthinduction}
\int_{M\cap B_R}\widetilde\sigma_{2q+2}\,dV_M
\le\int_{M\cap B_{2R}}\widetilde\sigma_{2q+2}\,\varphi_R^2\,dV_M
\le\frac{16\|\psi'\|_\infty^2}{(2q+2)R^2}
\int_{M\cap B_{2R}}\widetilde\sigma_{2q}\,dV_M.
\end{equation}
Now we prove \eqref{eq:growth} by induction on $q$. The initial case $q=0$ follows from the volume growth estimate \eqref{eq:area}.
If \eqref{eq:growth} holds for $q$, then \eqref{eq:growthinduction} implies that \eqref{eq:growth} holds for $q+1$.
\end{proof}
	
\subsection{The maximum-rank subset}
Suppose that $A\not\equiv0$, and let
\begin{equation*}
2m:=\max_M\operatorname{rank} A>0,\quad d:=n-2m.
\end{equation*}
Then the maximum-rank subset $$U:=\{p\in M:\operatorname{rank}A_p=2m\}$$ is nonempty and open \cite[Proposition 1.18]{DT}.
Applying the preceding estimate \eqref{eq:growth} with $q=m$ and $q=m-1$, we have
\begin{equation}\label{eq:topgrowth}
\int_{M\cap B_R}\widetilde\sigma_{2m}\,dV_M\le CR^d \quad\mbox{and}\quad
\int_{M\cap B_R}\widetilde\sigma_{2m-2}\,dV_M\le CR^{d+2}.
\end{equation}
We then establish the integral identity \eqref{eq:globaltest} over $U$.	
\begin{lem}\label{lem:rankdrop}
On $M\setminus U$, we have
\begin{equation*}
\widetilde{\sigma}_{2m}=0,\quad \widetilde{T}_{2m-2}A=0,\quad
\widetilde{T}_{2m-2}\nabla v=0.
\end{equation*}
Consequently, for each $\varphi\in C_c^\infty(M)$,
\begin{equation}\label{eq:globaltest}
2m\int_U\widetilde\sigma_{2m}v\varphi\,dV_M
=\int_U\langle\widetilde T_{2m-2}\nabla v,\nabla\varphi\rangle\,dV_M.
\end{equation}
\end{lem}
\begin{proof}
Fix an arbitrary point on $M\setminus U$.
Let $\lambda_1,-\lambda_1,\ldots,\lambda_k,-\lambda_k$ be the nonzero principal curvatures at this point, where $k<m$.
Then by \eqref{eq:austere-symmetric}, we have
\begin{equation*}
\widetilde\sigma_{2m}=\sigma_m(\lambda_1^2,\ldots,\lambda_k^2)=0.
\end{equation*}
It follows from \eqref{eq:signedeigen} and $\sigma_{m-1}(\lambda_1^2,\ldots,\widehat{\lambda_i^2},\ldots,\lambda_k^2)=0$ that \begin{equation*}
\widetilde T_{2m-2}A=0.
\end{equation*}
Let $e_{n+1}^\top$ denote the tangential component of $e_{n+1}$, so that $e_{n+1}^\top=e_{n+1}-v\nu$. For any $X\in TM$,
\begin{equation*}
\langle\nabla v,X\rangle=Xv
=\langle D_X\nu,e_{n+1}\rangle
=-\langle AX,e_{n+1}\rangle
=-\langle X,Ae_{n+1}^\top\rangle.
\end{equation*}
It follows that $\nabla v=-Ae_{n+1}^\top$, and thus
\begin{equation*}
\widetilde T_{2m-2}\nabla v=-\widetilde T_{2m-2}Ae_{n+1}^\top=0.
\end{equation*}
Applying \eqref{eq:jacobi} with $q=m-1$, multiplying by $\varphi$, and integrating by parts over $M$, we obtain
\begin{equation*}
2m\int_M\widetilde\sigma_{2m}v\varphi\,dV_M
=\int_M\langle\widetilde T_{2m-2}\nabla v,\nabla\varphi\rangle\,dV_M.
\end{equation*}
Since both integrands vanish on $M\setminus U$, the above identity gives \eqref{eq:globaltest}.
\end{proof}
	
\section{Gauss Parametrization on the Maximum-rank Subset}\label{sec:gauss}
In this section, we introduce the Gauss parametrization following the formulation in \cite{DG} and \cite[Section 7.3]{DT}.
This enables us to further analyze integrals over $U$.
	
First, we consider the relative nullity distribution $\Delta:=\ker A$ on the maximum-rank subset $U$.
By \cite[Proposition 1.18]{DT}, $\Delta$ is an integrable distribution of rank $d$, and every leaf of $\Delta$ is totally geodesic in $\mathbb{R}^{n+1}$.
If $d>0$, then by \cite[Corollary 7.8]{DT}, every leaf of $\Delta$ is complete, and hence an entire affine $d$-plane contained in $U$.
For the case $d=0$, every leaf of $\Delta$ is a single point.
	
Next, let $L$ denote the leaf space of $\Delta$, and let $\pi:U\rightarrow L$ be the quotient map.
Then $L$ is a $2m$-dimensional smooth manifold, and $\pi$ is a smooth submersion.
(In fact, one can realize $L$ as the subset consisting of the unique point on each leaf of $\Delta$ that is closest to the origin.)
Since the Gauss map $\nu: U\rightarrow\mathbf{S}^n$ is constant along each leaf of $\Delta$,
there is a smooth immersion $\overline{\nu}: L\rightarrow\mathbf{S}^n$ induced by $\overline{\nu}\circ\pi=\nu$.
Equip $L$ with the Riemannian metric induced by $\overline{\nu}$,
and let $NL$ be the normal bundle of $\overline{\nu}$.
For each $y\in L$ and any $p\in\pi^{-1}(y)$, we identify $T_yL$ with $\Delta_p^\perp$ and $N_yL$ with $\Delta_p$
via the differentials of the corresponding immersions.
The support function $\gamma:=\langle F,\nu\rangle$ is also constant along each leaf of $\Delta$,
and thus induces a function $\overline{\gamma}\in C^\infty(L)$ by $\overline{\gamma}\circ\pi=\gamma$.
	
We then state the Gauss parametrization and some basic properties in our setting,
based on \cite[Theorem 7.18 and Proposition 7.19]{DT}.
(Although the book \cite{DT} adopts the convention that manifolds are connected, we may allow $U$ and $L$ to be disconnected here.
Indeed, one can apply the Gauss parametrization to each connected component separately, and then take the disjoint union.)
Let $\nabla_L$ and $\operatorname{Hess}_L$ denote the gradient and the Hessian operator with respect to the induced metric on $L$, respectively.
The Gauss parametrization map $\Psi: NL\longrightarrow U$ given by
\begin{equation}\label{eq:param}
\Psi(y,w):=\overline{\gamma}(y)\,\overline{\nu}(y)+\nabla_L\overline{\gamma}(y)+w
\end{equation}
is a diffeomorphism.
Let $\alpha$ be the second fundamental form of $\overline{\nu}$, and let $B_w$ be the shape operator in direction $w\in NL$.
We identify $T_{(y,w)}NL$ with $T_yL\oplus N_yL$ via the isomorphism induced by the normal connection in $NL$.
Then for any $(Y,\xi)\in T_{(y,w)}NL$,
\begin{equation}\label{eq:DF}
d\Psi_{(y,w)}(Y,\xi)=P_wY+\alpha(Y,\nabla_L\overline{\gamma})+\xi,
\end{equation}
where
\begin{equation*}
P_w:=\overline{\gamma}\operatorname{Id}+\operatorname{Hess}_L\overline{\gamma}-B_w
\end{equation*}
is an invertible self-adjoint operator on $T_yL$.
In addition, we have
\begin{equation}\label{eq:Ainverse}
A\big|_{\Delta_{\Psi(y,w)}^\perp}=-P_w^{-1}.
\end{equation}
	
Finally, we compute the Jacobian of the above Gauss parametrization $\Psi$ and establish some basic estimates on $L$.
Let $dV_M$ and $dV_L$ denote the Riemannian volume measures on $M$ and $L$, respectively,
and let $dw$ denote the Euclidean volume measure on each fiber of $NL$.
\begin{lem}\label{lem:density}
For the Gauss parametrization $\Psi: NL\longrightarrow U$,
\begin{equation}\label{eq:jacobian}
dV_M=|\det P_w|\,dV_Ldw.
\end{equation}
Moreover,
\begin{equation*}
|\det P_w|=\frac1{\widetilde\sigma_{2m}}=\frac{1}{2\,\widetilde\sigma_{2m-2}}|P_w|^2.
\end{equation*}
\end{lem}
\begin{proof}
Fix an arbitrary point $(y,w)\in NL$.
Let $\{E_1, \ldots, E_{2m}\}$ and $\{\xi_1, \ldots, \xi_d\}$ be orthonormal bases for $T_yL$ and $N_yL$, respectively.
Then by \eqref{eq:DF}, the matrix of $d\Psi_{(y,w)}$ with respect to the ordered basis
$\left((E_1,0), \ldots, (E_{2m},0), (0,\xi_1), \ldots, (0,\xi_d)\right)$ is of the form
\begin{equation*}\begin{pmatrix}
\widetilde{P_w} & 0\\
* & I_d
\end{pmatrix},\end{equation*}
where $\widetilde{P_w}$ denotes the matrix of $P_w$ with respect to the ordered basis $(E_1, \ldots, E_{2m})$.
It follows that the Jacobian of $\Psi$ is $|\det \widetilde{P_w}|=|\det P_w|$, and hence we obtain \eqref{eq:jacobian}.

Let $\lambda_1,-\lambda_1,\ldots,\lambda_m,-\lambda_m$ be the nonzero principal curvatures of $M$ at $\Psi(y,w)$.
Then by \eqref{eq:Ainverse}, the eigenvalues of $P_w$ are $\lambda_1^{-1},-\lambda_1^{-1},\ldots,\lambda_m^{-1},-\lambda_m^{-1}$.
It follows from $\widetilde\sigma_{2m}=\prod_{i=1}^m\lambda_i^2$ and $\widetilde\sigma_{2m-2}=\sum_{i=1}^m\prod_{j\ne i}\lambda_j^2$
that
\begin{equation*}
|\det P_w|=\prod_{i=1}^m\lambda_i^{-2}=\frac1{\widetilde\sigma_{2m}},
\end{equation*}
\begin{equation*}
|P_w|^2=2\sum_{i=1}^m\lambda_i^{-2}=\frac{2\,\widetilde\sigma_{2m-2}}{\widetilde\sigma_{2m}}.
\end{equation*}
\end{proof}
	
To derive estimates on $L$, we define
\begin{equation}\label{eq:rho}
\rho:=\left(\overline{\gamma}^2+|\nabla_L\overline{\gamma}|^2\right)^{\frac12},
\end{equation}
so that $\rho(y)$ is the Euclidean distance from the origin to the leaf $\pi^{-1}(y)$.
It follows immediately from \eqref{eq:param} that
\begin{equation*}
|\Psi(y,w)|^2=\rho^2(y)+|w|^2.
\end{equation*}
By Tonelli's theorem, Lemma \ref{lem:density} and \eqref{eq:topgrowth}, we have
\begin{equation*}
\operatorname{Vol}\{\rho<R\}=\frac1{\omega_dR^d}\int_{\{\rho<R\}}\int_{|w|<R}1\,dwdV_L
\leq\frac1{\omega_dR^d}\int_{M\cap B_{\sqrt{2}R}}\widetilde\sigma_{2m}\,dV_M\leq\frac{C}{\omega_d},
\end{equation*}
where $\operatorname{Vol}\{\rho<R\}$ denotes the volume of $\{y\in L:\rho(y)<R\}$
with respect to $dV_L$, and $\omega_d$ denotes the volume of the Euclidean unit ball
in $\mathbb{R}^d$.
It follows that
\begin{equation*}
\operatorname{Vol}(L)=\lim_{R\to\infty}\operatorname{Vol}\{\rho<R\}\leq\frac{C}{\omega_d}.
\end{equation*}
Since $L$ is nonempty, we obtain
\begin{equation*}
0<\operatorname{Vol}(L)<\infty.
\end{equation*}
As the norm of a smooth section $(\overline{\gamma},\nabla_L\overline{\gamma})$,
the function $\rho$ is locally Lipschitz and hence differentiable almost everywhere.
The gradient $\nabla_L\rho$ exists almost everywhere, and satisfies the following estimate.
\begin{lem}\label{lem:energy}
For each $R>0$,
\begin{equation*}
\int_{\{\rho<R\}}|\nabla_L\rho|^2\,dV_L
\leq\int_{\{\rho<R\}}|P_0|^2\,dV_L\leq CR^2.
\end{equation*}
\end{lem}
\begin{proof}
On the subset $\{\rho>0\}$, we have
\begin{equation*}
\nabla_L\rho=\frac{\overline{\gamma}\nabla_L\overline{\gamma}+\operatorname{Hess}_L\overline{\gamma}\,(\nabla_L\overline{\gamma})}{\rho}
=\frac{P_0\nabla_L\overline{\gamma}}{\rho}.
\end{equation*}
At any point where $\rho$ is differentiable and $\rho=0$, the nonnegative function $\rho$ attains a local minimum, and thus $\nabla_L\rho=0$.
Since $\rho=0$ implies that $\overline{\gamma}=0$ and $\nabla_L\overline{\gamma}=0$, we obtain
\begin{equation}\label{eq:rhograd}
\rho\nabla_L\rho=P_0\nabla_L\overline{\gamma}\quad\hbox{a.e. on}\ L.
\end{equation}
It follows from \eqref{eq:rho} that $|\nabla_L\rho|\le|P_0|$ almost everywhere on $L$, and hence
\begin{equation*}
\int_{\{\rho<R\}}|\nabla_L\rho|^2\,dV_L\leq\int_{\{\rho<R\}}|P_0|^2\,dV_L.
\end{equation*}
Since $P_w=P_0-B_w$ and $\langle P_0,B_w\rangle$ is an odd function of $w$ on $N_yL$ for each $y\in L$,
\begin{align*}
\int_{|w|<R}|P_w|^2\,dw&=\int_{|w|<R}|P_0-B_w|^2\,dw\\
&=\omega_dR^d|P_0|^2-2\int_{|w|<R}\langle P_0,B_w\rangle\,dw+\int_{|w|<R}|B_w|^2\,dw\\
&\geq\omega_dR^d|P_0|^2.
\end{align*}
Then, by Tonelli's theorem, Lemma \ref{lem:density} and \eqref{eq:topgrowth}, we obtain
\begin{align*}
\int_{\{\rho<R\}}|P_0|^2\,dV_L
&\leq\frac1{\omega_dR^d}\int_{\{\rho<R\}}\int_{|w|<R}|P_w|^2\,dwdV_L\\
&\leq\frac2{\omega_dR^d}\int_{M\cap B_{\sqrt{2}R}}\widetilde\sigma_{2m-2}\,dV_M\leq CR^2.
\end{align*}
\end{proof}

\section{Proof of the Main Theorem}\label{sec:fiber}
In this section, we first establish the key integral identity \eqref{eq:average} stated in Lemma \ref{lem:average},
and then complete the proof of Theorem \ref{thm:main}. Finally, we present the proof of Corollary \ref{cor:analytic}.
	
The angle function $v=\langle\nu, e_{n+1}\rangle$ induces a smooth function
$\overline{v}:=\langle\overline{\nu},e_{n+1}\rangle$ on $L$, so that $\overline{v}\circ\pi=v$ and $0<\overline{v}\leq1$.
For any $p=\Psi(y,w)\in U$ and any $Y\in T_yL$,
\begin{equation}\label{eq:nabla_Lv}
\langle\nabla_L\overline{v},Y\rangle=Y\overline{v}=\langle D_Y\overline{\nu}, e_{n+1}\rangle
=\langle Y, e_{n+1}\rangle=\langle Y, e_{n+1}^\top\rangle.
\end{equation}
It follows that $|\nabla_L\overline{v}|\leq1$. Combining  $\nabla v=-Ae_{n+1}^\top$, \eqref{eq:Ainverse} and \eqref{eq:nabla_Lv}, we obtain
\begin{equation}\label{eq:liftgradient}
\nabla v=P_w^{-1}\nabla_L\overline{v}.
\end{equation}
Let $\psi\in C^\infty(\mathbb{R})$ be the cutoff function used in \eqref{eq:cutoff}, and let
\begin{equation*}
a(s):=\int_{\mathbb{R}^d}\psi(s^2+|z|^2)\,dz.
\end{equation*}
Then $a$ is a smooth function supported in $[-2,2]$, and $a(0)>0$.
In addition,
\begin{equation*}
a'(s)=2s\int_{\mathbb{R}^d}\psi'(s^2+|z|^2)\,dz
\end{equation*}
is also a smooth function supported in $[-2,2]$, and
\begin{equation}\label{eq:|a'|}
|a'(s)|\leq C|s|.
\end{equation}
\begin{lem}\label{lem:average}
For each $R>0$,
\begin{equation}\label{eq:average}
2m\int_L\overline{v}\,a(\rho/R)\,dV_L
=\frac1R\int_La'(\rho/R)\langle\nabla_L\overline{v}, \nabla_L\rho\rangle\,dV_L.
\end{equation}
\end{lem}
\begin{proof}
Taking $\varphi=\varphi_R=\psi(|F|^2/R^2)$ in \eqref{eq:globaltest}, we obtain
\begin{equation}\label{eq:globaltest2}
2m\int_U\widetilde\sigma_{2m}v\varphi_R\,dV_M
=\int_U\langle\widetilde{T}_{2m-2}\nabla v,\nabla\varphi_R\rangle\,dV_M.
\end{equation}
For the left side of \eqref{eq:globaltest2}, by Lemma \ref{lem:density}, we have
\begin{equation}\label{eq:testleft}
2m\int_U\widetilde{\sigma}_{2m}v\varphi_R\,dV_M
=2m\int_L\int_{N_yL}\overline{v}\,\psi\left(\frac{\rho^2+|w|^2}{R^2}\right)\,dw\,dV_L.
\end{equation}
Next we deal with the right side of \eqref{eq:globaltest2}.
It follows from \eqref{eq:signedeigen} and \eqref{eq:Ainverse} that
\begin{equation*}
\widetilde{T}_{2m-2}\big|_{\Delta_{\Psi(y,w)}^\perp}=\widetilde{\sigma}_{2m}P_w^2.
\end{equation*}
Then by \eqref{eq:liftgradient},
\begin{equation*}
\widetilde{T}_{2m-2}\nabla v=\widetilde{\sigma}_{2m}P_w\nabla_L\overline{v}.
\end{equation*}
It follows from \eqref{eq:cutoffnabla} and \eqref{eq:param} that
\begin{equation*}
\nabla\varphi_R=\frac2{R^2}\psi'\left(\frac{\rho^2+|w|^2}{R^2}\right)F^\top
=\frac2{R^2}\psi'\left(\frac{\rho^2+|w|^2}{R^2}\right)(\nabla_L\overline{\gamma}+w).
\end{equation*}
Since $w\in N_yL$ and $P_w\nabla_L\overline{v}\in T_yL$, we have
\begin{equation*}
\int_U\langle\widetilde{T}_{2m-2}\nabla v,\nabla\varphi_R\rangle\,dV_M
=\frac2{R^2}\int_L\int_{N_yL}\psi'\left(\frac{\rho^2+|w|^2}{R^2}\right)
\langle \nabla_L\overline{v}, P_w\nabla_L\overline{\gamma}\rangle\,dw\,dV_L.
\end{equation*}
The invariance of $dw$ under the reflection $w\mapsto-w$ implies that
\begin{equation*}
\int_{N_yL}\psi'\left(\frac{\rho^2+|w|^2}{R^2}\right)
\langle \nabla_L\overline{v}, P_w\nabla_L\overline{\gamma}\rangle\,dw
=\int_{N_yL}\psi'\left(\frac{\rho^2+|w|^2}{R^2}\right)
\langle \nabla_L\overline{v}, P_{-w}\nabla_L\overline{\gamma}\rangle\,dw.
\end{equation*}
Then by $P_0=\frac12(P_w+P_{-w})$ and \eqref{eq:rhograd},
\begin{equation}\label{eq:testright}
\int_U\langle\widetilde T_{2m-2}\nabla v,\nabla\varphi_R\rangle\,dV_M
=\frac2{R^2}\int_L\int_{N_yL}\psi'\left(\frac{\rho^2+|w|^2}{R^2}\right)
\rho\langle \nabla_L\overline{v}, \nabla_L\rho\rangle\,dw\,dV_L.
\end{equation}
Combining \eqref{eq:globaltest2}-\eqref{eq:testright} and substituting $w=Rz$, we obtain \eqref{eq:average}.
\end{proof}
	
\begin{proof}[Proof of Theorem \ref{thm:main}]
Assume for the sake of contradiction that $A\not\equiv0$, i.e., $m>0$.
We first consider the right side of \eqref{eq:average}.
For each $0<\varepsilon<1$ and each $R>0$, by \eqref{eq:|a'|}, $|\nabla_L\overline{v}|\leq1$ and Lemma \ref{lem:energy}, we have
\begin{align*}
\left|\frac1R\int_{\{\rho<\varepsilon R\}}a'(\rho/R)\langle\nabla_L\overline{v}, \nabla_L\rho\rangle\,dV_L\right|
&\leq\frac1R\int_{\{\rho<\varepsilon R\}}|a'(\rho/R)|\,|\nabla_L\overline{v}|\,|\nabla_L\rho|\,dV_L\\
&\leq\frac{C\varepsilon}{R}\int_{\{\rho<\varepsilon R\}}|\nabla_L\rho|\,dV_L\\
&\leq\frac{C\varepsilon}{R}\operatorname{Vol}(L)^{\frac12}
\bigg(\int_{\{\rho<\varepsilon R\}}|\nabla_L\rho|^2\,dV_L\bigg)^{\frac12}\leq C_1\varepsilon^2,
\end{align*}
\begin{align*}
\left|\frac1R\int_{\{\rho\geq\varepsilon R\}}a'(\rho/R)\langle\nabla_L\overline{v}, \nabla_L\rho\rangle\,dV_L\right|
&\leq\frac1R\int_{\{\varepsilon R\leq\rho<2R\}}|a'(\rho/R)|\,|\nabla_L\overline{v}|\,|\nabla_L\rho|\,dV_L\\
&\leq\frac{\|a'\|_\infty}R\int_{\{\varepsilon R\leq\rho<2R\}}|\nabla_L\rho|\,dV_L\\
&\leq\frac{\|a'\|_\infty}{R}\operatorname{Vol}\{\rho\geq\varepsilon R\}^{\frac12}
\bigg(\int_{\{\rho<2R\}}|\nabla_L\rho|^2\,dV_L\bigg)^{\frac12}\\
&\leq C_2\operatorname{Vol}\{\rho\geq\varepsilon R\}^{\frac12},
\end{align*}
where the constants $C_1, C_2$ are independent of both $\varepsilon$ and $R$.
For each fixed $\varepsilon>0$, $\operatorname{Vol}(L)<\infty$ implies that
\begin{equation*}
\lim_{R\rightarrow\infty}\operatorname{Vol}\{\rho\geq\varepsilon R\}=0.
\end{equation*}
Therefore, we obtain
\begin{equation*}
\limsup_{R\rightarrow\infty}
\left|\frac1R\int_La'(\rho/R)
\langle\nabla_L\rho,\nabla_L\overline{v}\rangle\,dV_L\right|
\leq C_1\varepsilon^2.
\end{equation*}
Letting $\varepsilon\rightarrow0$ shows that
\begin{equation}\label{contradictionleft}
\lim_{R\rightarrow\infty}\frac1R\int_La'(\rho/R)\langle\nabla_L\rho,\nabla_L\overline{v}\rangle\,dV_L=0.
\end{equation}
For the left side of \eqref{eq:average}, we have
\begin{equation*}
\lim_{R\rightarrow\infty}\overline{v}\,a(\rho/R)=\overline{v}\,a(0)>0,
\end{equation*}
\begin{equation*}
|\overline{v}\,a(\rho/R)|\leq\|a\|_{\infty}\overline{v}\leq\|a\|_\infty,
\end{equation*}
\begin{equation*}
0<\operatorname{Vol}(L)<\infty.
\end{equation*}
Then by the dominated convergence theorem,
\begin{equation}\label{contradictionright}
\lim_{R\to\infty}2m\int_L\overline{v}\,a(\rho/R)\,dV_L=2m\,a(0)\int_L\overline{v}\,dV_L>0.
\end{equation}
The contradiction follows from \eqref{contradictionleft}, \eqref{contradictionright} and \eqref{eq:average}.
\end{proof}
	
\begin{proof}[Proof of Corollary \ref{cor:analytic}]
The shape operator of a real-analytic hypersurface in Euclidean space is real-analytic.
For the graph of $f$, every $\sigma_r(A(x))$ defined in \eqref{eq:sigma-definition} is real-analytic because it is the sum of the principal minors of order $r$ of $A(x)$.
Since $f$ is nonaffine, Theorem \ref{thm:main} implies that $\sigma_{2q+1}(A(x))$ is not identically zero for some $q$.
If a real-analytic function on $\mathbb{R}^n$ is not identically zero, then its zero set has measure zero.
Every austere point $(x,f(x))$ satisfies $\sigma_{2q+1}(A(x))=0$, so the set of austere points on the graph has measure zero.
\end{proof}
	
\begin{AI}
The authors used AI to discuss proof strategies and improve the English writing.
The authors wrote all mathematical content according to their own understanding and take full responsibility for this manuscript.
\end{AI}


\begin{thebibliography}{99}
	

\bibitem{Almgren}
F. J. Almgren, Jr., \emph{Some interior regularity theorems for minimal surfaces and an extension of Bernstein's theorem}, Ann. of Math. (2) \textbf{84} (1966), 277--292.
	
\bibitem{Bernstein}
S. Bernstein, \emph{Sur un th\'eor\`eme de g\'eom\'etrie et son application aux \'equations aux d\'eriv\'ees partielles du type elliptique}, Comm. Soc. Math. Kharkov (2) \textbf{15} (1915), no. 1, 38--45.
	
\bibitem{BDG}
E. Bombieri, E. De Giorgi, and E. Giusti, \emph{Minimal cones and the Bernstein problem}, Invent. Math. \textbf{7} (1969), 243--268.
	
\bibitem{BG}
E. Bombieri and E. Giusti, \emph{Harnack's inequality for elliptic differential equations on minimal surfaces}, Invent. Math. \textbf{15} (1972), 24--46.
	
\bibitem{Bryant}
R. L. Bryant, \emph{Some remarks on the geometry of austere manifolds}, Bol. Soc. Brasil. Mat. (N.S.) \textbf{21} (1991), 133--157.

\bibitem{CMR}
G. Catino, P. Mastrolia and A. Roncoroni, \emph{Two rigidity results for stable minimal hypersurfaces}, Geom. Funct. Anal. \textbf{34} (2024), no. 1, 1--18.

\bibitem{CL23}
O. Chodosh and C. Li, \emph{Stable anisotropic minimal hypersurfaces in $\mathbb{R}^4$}, Forum Math. Pi \textbf{11} (2023), Paper No. e3, 22 pp.

\bibitem{CL24}
O. Chodosh and C. Li, \emph{Stable minimal hypersurfaces in $\mathbb{R}^4$}, Acta Math. \textbf{233} (2024), 1--31.
	
\bibitem{CLMS}
O. Chodosh, C. Li, P. Minter, and D. Stryker, \emph{Stable minimal hypersurfaces in $\mathbb{R}^5$}, Ann. of Math. (2) \textbf{204} (2026), no.~1, 423--453.
	
\bibitem{CM}
T. H. Colding and W. P. Minicozzi II, \emph{A Course in Minimal Surfaces}, Graduate Studies in Mathematics, vol. 121, American Mathematical Society, Providence, RI, 2011.
	
\bibitem{DG}
M. Dajczer and D. Gromoll, \emph{Gauss parametrizations and rigidity aspects of submanifolds}, J. Differential Geom. \textbf{22} (1985), 1--12.
	
\bibitem{DT}
M. Dajczer and R. Tojeiro, \emph{Submanifold Theory: Beyond an Introduction}, Universitext, Springer, New York, 2019.
	
\bibitem{DV}
M. Dajczer and T. Vlachos, \emph{A new class of austere submanifolds}, Comm. Anal. Geom. \textbf{31} (2023), no. 4, 879--893.

\bibitem{DeGiorgi}
E. De Giorgi, \emph{Una estensione del teorema di Bernstein}, Ann. Scuola Norm. Sup. Pisa Cl. Sci. (3) \textbf{19} (1965), 79--85.

\bibitem{Ding}	
Q. Ding, \emph{A Bernstein type theorem for minimal hypersurfaces via Gauss maps}, J. Funct. Anal. \textbf{278} (2020), no. 11, Paper No. 108469, 18 pp.

	
\bibitem{dCP}
M. do Carmo and C. K. Peng, \emph{Stable complete minimal surfaces in $\mathbb{R}^3$ are planes}, Bull. Amer. Math. Soc. (N.S.) \textbf{1} (1979), 903--906.
	
\bibitem{Farina}
A. Farina, \emph{A sharp Bernstein-type theorem for entire minimal graphs}, Calc. Var. Partial Differential Equations \textbf{57} (2018), Paper No. 123, 5 pp.
	
\bibitem{FCS}
D. Fischer-Colbrie and R. Schoen, \emph{The structure of complete stable minimal surfaces in 3-manifolds of non-negative scalar curvature}, Comm. Pure Appl. Math. \textbf{33} (1980), no. 2, 199--211.
	
\bibitem{Fleming}
W. H. Fleming, \emph{On the oriented Plateau problem}, Rend. Circ. Mat. Palermo (2), \textbf{11} (1962), 69--90.

\bibitem{GZ}
J. Ge and Y. Zhou, \emph{Austere matrices, austere submanifolds and Dupin hypersurfaces}, Adv. Math. \textbf{482} (2025),
Paper No. 110645, 27 pp.
	
\bibitem{GT}
D. Gilbarg and N.~S. Trudinger, \emph{Elliptic Partial Differential Equations of Second Order}, Classics in Mathematics, Springer, Berlin, 2001.
	
	
\bibitem{HL}
R. Harvey and H. B. Lawson, Jr., \emph{Calibrated geometries}, Acta Math. \textbf{148} (1982), 47--157.

\bibitem{HJW}	
S. Hildebrandt, J. Jost, and K.-O. Widman, \emph{Harmonic mappings and minimal submanifolds}, Invent. Math. \textbf{62} (1980), 269--298.

\bibitem{HLW}
H. Hong, H. Li, and G. Wang, \emph{The stable Bernstein theorem in $\mathbb{R}^7$}, arXiv:2609.15720.
	

\bibitem{JXY18}	
J. Jost, Y.-L. Xin, and L. Yang, \emph{A spherical Bernstein theorem for minimal submanifolds of higher codimension}, Calc. Var. Partial Differential Equations \textbf{57} (2018), no. 6, Paper No. 166, 21 pp.

	
\bibitem{Mazet}
L. Mazet, \emph{Stable minimal hypersurfaces in $\mathbb{R}^6$}, arXiv:2405.14676.
	
\bibitem{Moser}
J. Moser, \emph{On Harnack's theorem for elliptic differential equations}, Comm. Pure Appl. Math. \textbf{14} (1961), 577--591.

\bibitem{Pogorelov}	
A. V. Pogorelov, \emph{On the stability of minimal surfaces}, Dokl. Akad. Nauk SSSR \textbf{260} (1981), no. 2, 293--295.

\bibitem{Reilly}
R. C. Reilly, \emph{Variational properties of functions of the mean curvatures for hypersurfaces in space forms}, J. Differential Geom. \textbf{8} (1973), 465--477.
	
\bibitem{Simons}
J. Simons, \emph{Minimal varieties in Riemannian manifolds}, Ann. of Math. (2) \textbf{88} (1968), 62--105.
	
\bibitem{TTWW}
C.-J. Tsai, M.-P. Tsui, J. Wan, and M.-T. Wang, \emph{Constructing entire minimal graphs by evolving planes}, Calc. Var. Partial Differential Equations \textbf{65} (2026), Paper No. 196, 20 pp.
\end{thebibliography}
\end{document}